\documentclass[11pt,a4paper]{article}

\usepackage[T1]{fontenc}
\usepackage[utf8]{inputenc}
\usepackage{lmodern}
\usepackage{amsmath,amssymb,amsthm,mathtools}
\usepackage[a4paper,margin=1.1in]{geometry}
\usepackage{microtype}
\usepackage{hyperref}

\hypersetup{
    colorlinks=true,
    linkcolor=blue,
    citecolor=blue,
    urlcolor=blue
}

\newtheorem{theorem}{Theorem}[section]
\newtheorem{proposition}[theorem]{Proposition}
\newtheorem{lemma}[theorem]{Lemma}
\newtheorem{corollary}[theorem]{Corollary}

\theoremstyle{definition}

\theoremstyle{remark}
\newtheorem{remark}[theorem]{Remark}

\newcommand{\N}{\mathbb{N}}

\newcommand{\RH}{\mathrm{RH}}
\newcommand{\e}{\mathrm{e}}

\title{
Restricted Primorial Criteria and Second-Order Extremal Values
of the Euler Totient Function Equivalent to the Riemann Hypothesis
}

\author{
Abdelhai Doukali\\
\small Independent researcher
}

\date{}

\begin{document}

\maketitle


\begin{abstract}
Let $\varphi$ denote Euler's totient function,
let $\gamma$ be the Euler--Mascheroni constant,
and let $F$ be a fixed finite set of primes.
Put
\[
S_F=\{n\in\N:p\nmid n\text{ for every }p\in F\},
\qquad
\e^{\gamma_F}
=\e^\gamma\prod_{p\in F}\left(1-\frac1p\right).
\]
For $n\in S_F$, $n\geq2$, define
\[
c_F(n)=
\left(
\frac{n}{\varphi(n)}
-\e^{\gamma_F}\log\log n
\right)\sqrt{\log n}.
\]
We establish an exact finite-factor transfer identity
relating $c_F$ to the unrestricted discrepancy studied
by Nicolas. Using his second-order extremal theorem,
we prove that
\[
\limsup_{\substack{n\to\infty\\n\in S_F}}c_F(n)
=
\begin{cases}
\e^{\gamma_F}(4+\gamma-\log(4\pi)),
&\text{if the Riemann hypothesis holds},\\
+\infty,
&\text{otherwise}.
\end{cases}
\]
If the Riemann hypothesis fails, the restricted
discrepancy is also unbounded below along restricted
primorials formed from the smallest admissible primes.
We also generalize Nicolas's first-order primorial criterion:
for every fixed finite $F$, the Riemann hypothesis is equivalent to
\[
\frac{Q_j(F)}{\varphi(Q_j(F))}
>\e^{\gamma_F}\log\log Q_j(F)\qquad(j\geq1),
\]
where $Q_j(F)$ is the product of the first $j$ primes outside $F$.
Furthermore, a quantitative consequence of Nicolas's estimates
under the Riemann hypothesis yields an explicit, effectively
computable threshold beyond which the restricted
discrepancy is strictly smaller than its critical
second-order constant.
The results extend the second-order extremal theory
of the reciprocal totient function to integers
avoiding an arbitrary fixed finite set of primes.
\end{abstract}

\medskip


\medskip


\section{Introduction}

Let $\varphi(n)$ denote Euler's totient function
and let $\gamma$ be the Euler--Mascheroni constant.
The classical theorem of Landau \cite{Landau1903} (see also \cite[Eq.~(1.1)]{Nicolas2024}) states that
\begin{equation}
\label{eq:landau}
\limsup_{n\to\infty}
\frac{n}{\varphi(n)\log\log n}
=\e^\gamma.
\end{equation}

Writing
\[
p_1=2<p_2=3<\cdots
\]
for the increasing sequence of primes, define
\[
N_m=\prod_{i=1}^{m}p_i,
\qquad N_0=1.
\]

Nicolas \cite{Nicolas1983} proved that the Riemann
hypothesis is equivalent to the inequalities
\begin{equation}
\label{eq:nicolas-classical}
\frac{N_m}{\varphi(N_m)}
>
\e^\gamma\log\log N_m
\qquad(m\geq1).
\end{equation}

If the Riemann hypothesis fails, the inequalities
\eqref{eq:nicolas-classical} hold for infinitely
many indices and fail for infinitely many indices.

In subsequent work, Nicolas \cite[Eq.~(1.2)]{Nicolas2012}
introduced the normalized discrepancy
\begin{equation}
\label{eq:c0}
c(n)=
\left(
\frac{n}{\varphi(n)}
-\e^\gamma\log\log n
\right)\sqrt{\log n},
\qquad n\geq2.
\end{equation}

Throughout this paper, \emph{second-order extremal behavior} refers
to the limiting upper behavior of the discrepancy obtained
by subtracting the leading maximal-order term and multiplying
by $\sqrt{\log n}$.

Nicolas proved \cite[Theorem~1.1]{Nicolas2012} that, under the Riemann hypothesis,
\begin{equation}
\label{eq:nicolas-second-order}
\limsup_{n\to\infty}c(n)
=
\e^\gamma(4+\gamma-\log(4\pi)).
\end{equation}

Moreover, Nicolas \cite[discussion following Eq.~(1.10)]{Nicolas2012}
established that, if the Riemann hypothesis fails, the sequence
$(c(N_m))_{m\geq1}$ is unbounded both above and below.

The constant appearing in
\eqref{eq:nicolas-second-order} is
\begin{equation}
\label{eq:delta}
\delta
=
\e^\gamma(4+\gamma-\log(4\pi))
=
3.6444150964\ldots.
\end{equation}

More recently, Nicolas \cite[Theorem~1.1]{Nicolas2024}
established a Robin-type inequality for the
reciprocal totient function involving this
critical constant.

The first-order extremal theory extends naturally
to integers from which specified prime factors
are excluded. Indeed, the general theorems of
T\'oth and Wirsing \cite{TothWirsing2003}
provide the corresponding restricted
maximal-order formulas.

We extend Nicolas's classical primorial criterion to integers
whose prime factors avoid an arbitrary fixed finite set $F$.
When $F=\{p_1,\ldots,p_k\}$, this framework reduces to the
exclusion of the first $k$ primes.

Beyond this first-order criterion, we investigate the second-order
extremal behavior of the reciprocal totient function over all
admissible integers and establish an effective eventual upper
inequality at the sharp second-order constant.
The analytic inputs are Nicolas's classical criterion and his
second-order estimates; no new estimates concerning the zeros of
the Riemann zeta function are asserted.

For comparison, Robin's criterion concerns the divisor-sum function
$\sigma(n)=\sum_{d\mid n}d$
\cite{Robin1984}, while explicit reciprocal-totient estimates go back
to Rosser and Schoenfeld \cite{RosserSchoenfeld1962}.

The purpose of this paper is to establish the generalized
first-order criterion and develop the corresponding second-order
extremal theory under finite prime exclusions.

Our approach is based on an exact transfer identity.
It permits the application of Nicolas's
second-order theorem without reproducing the
analytic arguments involving the zeros of the
Riemann zeta function.

\section{Notation and first-order extremal values}

Throughout the paper, $F$ denotes a fixed finite
set of primes; $O_F$ permits a constant depending only on $F$. Define
\begin{equation}
\label{eq:PF}
P_F=\prod_{p\in F}p,
\qquad
S_F=\{n\in\N:\gcd(n,P_F)=1\}.
\end{equation}

We also put
\begin{equation}
\label{eq:CF}
C_F
=
\frac{\varphi(P_F)}{P_F}
=
\prod_{p\in F}\left(1-\frac1p\right)
\end{equation}
and
\begin{equation}
\label{eq:gammaF}
\gamma_F=\gamma+\log C_F.
\end{equation}

Thus
\[
\e^{\gamma_F}=C_F\e^\gamma.
\]

For the empty set, we use the conventions
\[
P_{\varnothing}=1,\qquad
C_{\varnothing}=1,\qquad
S_{\varnothing}=\N,\qquad
\gamma_{\varnothing}=\gamma.
\]

Let
\[
q_1<q_2<\cdots
\]
be the increasing sequence of primes not belonging
to $F$, and define the restricted primorials
\begin{equation}
\label{eq:restricted-primorials}
Q_j(F)=\prod_{i=1}^{j}q_i,
\qquad j\geq1.
\end{equation}

For $n\in S_F$, $n\geq2$, define
\begin{equation}
\label{eq:cF}
c_F(n)=
\left(
\frac{n}{\varphi(n)}
-\e^{\gamma_F}\log\log n
\right)\sqrt{\log n}.
\end{equation}

Finally, let
\begin{equation}
\label{eq:deltaF}
\delta_F
=
C_F\delta
=
\e^{\gamma_F}(4+\gamma-\log(4\pi)).
\end{equation}

\begin{proposition}[Restricted first-order extremal values]
\label{prop:first-order}
For every finite set $F$ of primes, the following
identities hold unconditionally:
\begin{align}
\limsup_{\substack{n\to\infty\\n\in S_F}}
\frac{\sigma(n)}{n\log\log n}
&=\e^{\gamma_F},
\label{eq:sigma-first}\\
\limsup_{\substack{n\to\infty\\n\in S_F}}
\frac{n}{\varphi(n)\log\log n}
&=\e^{\gamma_F},
\label{eq:phi-first}\\
\liminf_{\substack{n\to\infty\\n\in S_F}}
\frac{\varphi(n)\log\log n}{n}
&=\e^{-\gamma_F}.
\label{eq:phi-min}
\end{align}
\end{proposition}

\begin{proof}
Apply the restricted maximal-order theorem of
T\'oth and Wirsing
\cite[Corollary~2]{TothWirsing2003}
to the nonnegative multiplicative functions
\[
f(n)=\frac{\sigma(n)}n,
\qquad
g(n)=\frac{n}{\varphi(n)}.
\]

For $h=f,g$, define $\rho_h(p)=\sup_{\nu\geq0}h(p^\nu)$. Their local suprema satisfy
\[
\rho_f(p)=\rho_g(p)
=\left(1-\frac1p\right)^{-1}.
\]
Consequently,
\[
\prod_p
\left(1-\frac1p\right)\rho_f(p)
=
\prod_p
\left(1-\frac1p\right)\rho_g(p)
=1.
\]

Choosing the prime-power exponents equal to $1$,
the approximation products are
\[
\prod_p\frac{f(p)}{\rho_f(p)}
=
\prod_p(1-p^{-2})
=\frac1{\zeta(2)}>0
\]
and
\[
\prod_p\frac{g(p)}{\rho_g(p)}=1.
\]

For either function $h=f,g$, the restricted product is
\[
R_F(h)=\prod_{p\notin F}(1-1/p)\rho_h(p)=1.
\]
The restricted approximation products are, respectively,
\[
\prod_{p\notin F}\frac{f(p)}{\rho_f(p)}
=\frac{1}{\zeta(2)\prod_{p\in F}(1-p^{-2})}>0,
\qquad
\prod_{p\notin F}\frac{g(p)}{\rho_g(p)}=1.
\]
Corollary~2 of \cite{TothWirsing2003}, which provides the
restricted versions of Theorems~1 and~3, applies here. Its
hypotheses are satisfied: the local suprema are finite, the
restricted product $R_F(h)$ converges, the restricted
approximation product is positive, $e_p=1=p^{o(1)}$, and
$\sum_{p\in F}1/p<\infty$ since $F$ is finite. The local suprema
need not be attained. The resulting maximal order
constant is $\e^\gamma C_F R_F(h)=\e^{\gamma_F}$.
This proves \eqref{eq:sigma-first}
and \eqref{eq:phi-first}.

Taking reciprocals in \eqref{eq:phi-first}
gives \eqref{eq:phi-min}.
\end{proof}

\section{The exact finite-factor transfer identity}

The following identity is the principal elementary
ingredient of the paper.

\begin{lemma}[Exact transfer identity]
\label{lem:transfer}
Let $F$ be a finite set of primes and let
$n\in S_F$, $n\geq2$. Then
\begin{align}
c_F(n)
={}&
C_Fc(P_Fn)
\sqrt{\frac{\log n}{\log(P_Fn)}}
\nonumber\\
&+
\e^{\gamma_F}\sqrt{\log n}
\log\left(
1+\frac{\log P_F}{\log n}
\right).
\label{eq:transfer}
\end{align}
\end{lemma}

\begin{proof}
Since $\gcd(n,P_F)=1$, multiplicativity gives
\[
\varphi(P_Fn)=\varphi(P_F)\varphi(n).
\]
Therefore,
\[
\frac{n}{\varphi(n)}
=
C_F\frac{P_Fn}{\varphi(P_Fn)}.
\]

Using $\e^{\gamma_F}=C_F\e^\gamma$, we obtain
\begin{align*}
\frac{n}{\varphi(n)}
-\e^{\gamma_F}\log\log n
={}&
C_F
\left(
\frac{P_Fn}{\varphi(P_Fn)}
-\e^\gamma\log\log(P_Fn)
\right)\\
&+
\e^{\gamma_F}
\left(
\log\log(P_Fn)-\log\log n
\right).
\end{align*}

Multiplication by $\sqrt{\log n}$ gives
\eqref{eq:transfer}.
\end{proof}

\begin{corollary}[Bounds for the correction]
\label{cor:correction}
Put $a_F=\log P_F$ and $t=\log n$.
The correction term in \eqref{eq:transfer} satisfies
\begin{equation}
\label{eq:correction-bound}
0\leq
\e^{\gamma_F}\sqrt{t}
\log\left(1+\frac{a_F}{t}\right)
\leq
\frac{\e^{\gamma_F}a_F}{\sqrt{t}}.
\end{equation}

Moreover,
\begin{equation}
\label{eq:correction-expansion}
\e^{\gamma_F}\sqrt{t}
\log\left(1+\frac{a_F}{t}\right)
=
\frac{\e^{\gamma_F}a_F}{\sqrt{t}}
+O_F(t^{-3/2}).
\end{equation}
\end{corollary}

\begin{proof}
The inequalities follow from
\[
0\leq\log(1+u)\leq u
\qquad(u\geq0).
\]
The asymptotic expansion follows from the
Taylor expansion of $\log(1+u)$ at $u=0$.
\end{proof}

\begin{remark}
\label{rem:unconditional-transfer}
The identity \eqref{eq:transfer} and the bounds
in Corollary~\ref{cor:correction} are unconditional.
In particular, they do not require any hypothesis
concerning the zeros of the Riemann zeta function.
\end{remark}

\subsection{Transfer along restricted primorials}

For a fixed finite set $F$, every sufficiently
large restricted primorial contains all primes
up to its largest prime factor except those
belonging to $F$.

\begin{lemma}
\label{lem:primorial-correspondence}
For every sufficiently large integer $j$, there
exists an integer $m=m(j)$ such that
\begin{equation}
\label{eq:primorial-correspondence}
P_FQ_j(F)=N_m.
\end{equation}
Furthermore, as $j$ ranges over all sufficiently
large integers, $m(j)$ ranges over all sufficiently
large integers.
\end{lemma}

\begin{proof}
Let $r=|F|$.
For sufficiently large $j$, every prime in $F$ is
smaller than $q_j$; this condition is vacuous when
$F=\varnothing$. Hence precisely $r$ of the primes
not exceeding $q_j$ belong to $F$.

Consequently, $q_j=p_{j+r}$, and
\[
P_FQ_j(F)
=
\prod_{p\leq q_j}p
=
N_{j+r}.
\]
Thus one may take $m(j)=j+r$.
\end{proof}

\begin{lemma}[Stability of extended-real limits]
\label{lem:limit-stability}
If $x_j\in\mathbb R$, $\alpha_j>0$, $\alpha_j\to1$ and
$\beta_j\to0$, then $x_j$ and $\alpha_j x_j+\beta_j$ have
identical upper and lower limits in the extended real line.
\end{lemma}
\begin{proof}
Along any subsequence on which $x_j$ tends to a finite limit,
$\alpha_j x_j+\beta_j$ tends to the same limit. If the limit is
$+\infty$ or $-\infty$, the same conclusion follows from
$\alpha_j\to1$, eventual positivity of $\alpha_j$, and
$\beta_j\to0$. Conversely, writing $y_j=\alpha_j x_j+\beta_j$,
the identity $x_j=(y_j-\beta_j)/\alpha_j$ gives the same
conclusion for every finite or infinite limit of $y_j$. Thus the two
sequences have identical extended-real subsequential limits,
which proves the assertion.
\end{proof}

\begin{proposition}[Primorial transfer principle]
\label{prop:primorial-transfer}
For every fixed finite set $F$,
\begin{align}
\limsup_{j\to\infty}c_F(Q_j(F))
&=
C_F\limsup_{m\to\infty}c(N_m),
\label{eq:primorial-limsup}\\
\liminf_{j\to\infty}c_F(Q_j(F))
&=
C_F\liminf_{m\to\infty}c(N_m),
\label{eq:primorial-liminf}
\end{align}
where the limits are understood in the extended
real numbers.
\end{proposition}

\begin{proof}
By Lemma~\ref{lem:primorial-correspondence},
for all sufficiently large $j$ we have
\[
P_FQ_j(F)=N_{j+|F|}.
\]

Applying Lemma~\ref{lem:transfer} with
$n=Q_j(F)$ gives
\begin{align*}
c_F(Q_j(F))
={}&
C_Fc(N_{j+|F|})
\sqrt{
\frac{\log Q_j(F)}
{\log N_{j+|F|}}
}\\
&+
O_F\left(
\frac1{\sqrt{\log Q_j(F)}}
\right).
\end{align*}

Since
\[
\log N_{j+|F|}
=
\log Q_j(F)+\log P_F,
\]
we have
\[
\sqrt{
\frac{\log Q_j(F)}
{\log N_{j+|F|}}
}
\longrightarrow1.
\]

Apply Lemma~\ref{lem:limit-stability} to $x_j=C_Fc(N_{j+|F|})$.

The asserted identities follow.
\end{proof}

\section{Restricted second-order maximal values}

We recall the following results of Nicolas
\cite[Theorem~1.1, Lemma~3.1 and the discussion following Eq.~(1.10)]{Nicolas2012}.

Under the Riemann hypothesis,
\begin{equation}
\label{eq:nicolas-limsups}
\limsup_{n\to\infty}c(n)
=
\limsup_{m\to\infty}c(N_m)
=
\delta.
\end{equation}

If the Riemann hypothesis fails, then
\begin{equation}
\label{eq:nicolas-oscillation}
\limsup_{m\to\infty}c(N_m)=+\infty,
\qquad
\liminf_{m\to\infty}c(N_m)=-\infty.
\end{equation}

We now establish the restricted analogue.

\begin{theorem}[Restricted second-order extremal theorem]
\label{thm:main}
Let $F$ be any fixed finite set of primes.
Then
\begin{equation}
\label{eq:main}
\boxed{
\limsup_{\substack{n\to\infty\\n\in S_F}}
c_F(n)
=
\begin{cases}
\delta_F,&\text{if $\RH$ holds},\\
+\infty,&\text{if $\RH$ fails}.
\end{cases}
}
\end{equation}

Moreover, under $\RH$,
\begin{equation}
\label{eq:restricted-primorial-limsup}
\limsup_{j\to\infty}c_F(Q_j(F))
=\delta_F.
\end{equation}

If $\RH$ fails, then
\begin{equation}
\label{eq:restricted-oscillation}
\limsup_{j\to\infty}c_F(Q_j(F))=+\infty,
\qquad
\liminf_{j\to\infty}c_F(Q_j(F))=-\infty.
\end{equation}
\end{theorem}

\begin{proof}
Assume first that $\RH$ holds.

By \eqref{eq:nicolas-limsups}, for every
$\varepsilon>0$ there exists $M_\varepsilon$
such that
\[
c(m)\leq\delta+\varepsilon
\qquad(m\geq M_\varepsilon).
\]

For sufficiently large $n\in S_F$, the transfer
identity \eqref{eq:transfer} therefore gives
\begin{align*}
c_F(n)
&\leq
C_F(\delta+\varepsilon)
\sqrt{\frac{\log n}{\log(P_Fn)}}
+
\frac{\e^{\gamma_F}\log P_F}{\sqrt{\log n}}\\
&\leq
C_F(\delta+\varepsilon)
+
\frac{\e^{\gamma_F}\log P_F}{\sqrt{\log n}}.
\end{align*}

Here we have used $\delta+\varepsilon>0$ and
\[
0<
\sqrt{\frac{\log n}{\log(P_Fn)}}
\leq1.
\]

Taking the upper limit yields
\[
\limsup_{\substack{n\to\infty\\n\in S_F}}
c_F(n)
\leq C_F(\delta+\varepsilon).
\]

Letting $\varepsilon\to0^+$ gives
\begin{equation}
\label{eq:main-upper}
\limsup_{\substack{n\to\infty\\n\in S_F}}
c_F(n)\leq\delta_F.
\end{equation}

On the other hand,
Proposition~\ref{prop:primorial-transfer}
and \eqref{eq:nicolas-limsups} imply
\[
\limsup_{j\to\infty}c_F(Q_j(F))
=
C_F\delta
=
\delta_F.
\]

Since $Q_j(F)\in S_F$, we conclude that
\[
\limsup_{\substack{n\to\infty\\n\in S_F}}
c_F(n)\geq\delta_F.
\]

Together with \eqref{eq:main-upper}, this proves
\eqref{eq:main} under $\RH$.

Assume now that $\RH$ fails.
By \eqref{eq:nicolas-oscillation} and
Proposition~\ref{prop:primorial-transfer},
\[
\limsup_{j\to\infty}c_F(Q_j(F))=+\infty
\]
and
\[
\liminf_{j\to\infty}c_F(Q_j(F))=-\infty.
\]

The first of these identities immediately implies
\[
\limsup_{\substack{n\to\infty\\n\in S_F}}
c_F(n)=+\infty.
\]

This completes the proof.
\end{proof}

\begin{corollary}
\label{cor:RH-equivalence}
For every fixed finite set $F$ of primes, the
following assertions are equivalent:
\begin{enumerate}
\item The Riemann hypothesis holds.
\item
\[
\limsup_{\substack{n\to\infty\\n\in S_F}}
c_F(n)<+\infty.
\]
\item
\[
\limsup_{\substack{n\to\infty\\n\in S_F}}
c_F(n)=\delta_F.
\]
\item
\[
\limsup_{j\to\infty}c_F(Q_j(F))=\delta_F.
\]
\item The sequence $c_F(Q_j(F))$ is bounded above.
\end{enumerate}
\end{corollary}

\begin{proof}
All the equivalences follow directly from
Theorem~\ref{thm:main}.
\end{proof}

\subsection{A generalized restricted Nicolas criterion}

\begin{theorem}[Generalized restricted Nicolas criterion]
\label{thm:generalized-nicolas}
For every fixed finite set $F$ of primes, the following assertions
are equivalent:
\begin{enumerate}
\item The Riemann hypothesis holds.
\item For every $j\geq1$,
\begin{equation}
\label{eq:generalized-nicolas}
\frac{Q_j(F)}{\varphi(Q_j(F))}
>\e^{\gamma_F}\log\log Q_j(F).
\end{equation}
\item Inequality \eqref{eq:generalized-nicolas} holds for every
sufficiently large $j$.
\item The sequence $c_F(Q_j(F))$ is bounded below.
\item $\displaystyle\liminf_{j\to\infty}c_F(Q_j(F))\geq0$.
\end{enumerate}
If $\RH$ fails, inequality \eqref{eq:generalized-nicolas} and its
strict reverse each hold for infinitely many indices $j$.
\end{theorem}

\begin{proof}
Assume $\RH$ and fix $j\geq1$. Write $q_j=p_m$ and put
\[
F_j=\{p\in F:p\leq q_j\}.
\]
By construction, $N_m=P_{F_j}Q_j(F)$ and
$\gcd(P_{F_j},Q_j(F))=1$. Multiplicativity of $\varphi$ and
Nicolas's classical criterion \eqref{eq:nicolas-classical} give
\[
\frac{Q_j(F)}{\varphi(Q_j(F))}
=C_{F_j}\frac{N_m}{\varphi(N_m)}
>C_{F_j}\e^\gamma\log\log N_m.
\]
Since $F_j\subseteq F$, we have $C_{F_j}\geq C_F$.
If $Q_j(F)\geq3$, then $N_m\geq Q_j(F)$ and
$\log\log Q_j(F)>0$. Hence
\[
C_{F_j}\e^\gamma\log\log N_m
\geq C_F\e^\gamma\log\log Q_j(F)
=\e^{\gamma_F}\log\log Q_j(F).
\]
If $Q_j(F)=2$, which occurs precisely when $2\notin F$ and
$j=1$, the desired inequality follows immediately from
$\log\log 2<0$. This proves (1)$\Rightarrow$(2), including
$F=\varnothing$.

Inequality \eqref{eq:generalized-nicolas} is equivalent to
$c_F(Q_j(F))>0$. Thus (2)$\Rightarrow$(3)$\Rightarrow$(5).
A sequence with nonnegative lower limit is bounded below, since
its sufficiently late terms exceed $-1$ and the remaining terms
form a finite set. Hence (5)$\Rightarrow$(4).
If $\RH$ fails, Theorem~\ref{thm:main}, specifically
\eqref{eq:restricted-oscillation}, gives
$\liminf_{j\to\infty}c_F(Q_j(F))=-\infty$, contradicting (4).
This proves (4)$\Rightarrow$(1).
The two oscillation identities in \eqref{eq:restricted-oscillation}
also give infinitely many positive and infinitely many negative
values of $c_F(Q_j(F))$, proving the final assertion.
\end{proof}

\begin{remark}
For $F=\varnothing$, the criterion recovers Nicolas's classical
criterion. For $F=\{p_1,\ldots,p_k\}$ it gives the criterion
for exclusion of the first $k$ primes. The use of $F_j$ in the forward implication
is essential to cover indices preceding the largest excluded prime.
\end{remark}

\begin{proposition}[Unconditional lower extremal value]
\label{prop:liminf}
For every finite set $F$ of primes,
\[
\liminf_{\substack{n\to\infty\\n\in S_F}}
c_F(n)=-\infty.
\]
\end{proposition}

\begin{proof}
Let $q$ tend to infinity through primes not
belonging to $F$. Then
\[
c_F(q)=
\left(
\frac{q}{q-1}
-\e^{\gamma_F}\log\log q
\right)\sqrt{\log q}.
\]
Since
\[
\frac{q}{q-1}\longrightarrow1,
\qquad
\log\log q\longrightarrow+\infty,
\]
we obtain $c_F(q)\to-\infty$.
\end{proof}

\section{Effective inequalities at the critical constant}

The asymptotic identity in Theorem~\ref{thm:main}
does not by itself determine whether $c_F(n)$
is eventually smaller than $\delta_F$.

For this purpose, we derive a quantitative upper
bound valid for all sufficiently large integers
from Nicolas's estimates for primorials
\cite[Lemma~3.1 and Eq.~(3.3)]{Nicolas2012}.

\begin{lemma}[Quantitative consequence of Nicolas's estimates]
\label{lem:quantitative}
Assume $\RH$. Then
\begin{equation}
\label{eq:quantitative-upper}
c(n)\leq
\delta-\frac{b}{\log\log n}
\qquad(\log n\geq T),
\end{equation}
where one may take
\[
b=0.035,\qquad T=\exp(100).
\]
\end{lemma}

\begin{proof}
Let $\omega(n)$ denote the number of distinct
prime divisors of $n$, and put $m=\omega(n)$.

Nicolas \cite[Lemma~3.1]{Nicolas2012}
gives, for $n\geq2$ and $m=\omega(n)$,
\[
c(n)\leq c(N_m).
\]

Furthermore, under $\RH$, \cite[Proposition~3.1, Eq.~(3.3)]{Nicolas2012},
specialized to $x=p_m$, gives
\begin{equation}
\label{eq:nicolas-gap}
c(N_m)
\leq
\delta-\frac{0.07}{\log p_m}
\qquad(p_m\geq10^9).
\end{equation}

Rosser and Schoenfeld's bound, as quoted in
\cite[Eq.~(1.14)]{Nicolas2012}, gives
$\theta(x)>0.84x$ for $x>101$, where
$\theta(x)=\sum_{p\leq x}\log p$.
In particular, $\theta(x)>x/2$ for $x>101$.

Since $N_m\leq n$, we have
\[
\theta(p_m)=\log N_m\leq\log n.
\]

Consequently, whenever
\[
p_m\geq 10^9,
\]
we obtain
\[
p_m\leq2\log n.
\]

For $\log n\geq2$, it follows that
\[
\log p_m
\leq\log(2\log n)
\leq2\log\log n.
\]

Combining this with \eqref{eq:nicolas-gap}
gives
\[
c(n)
\leq
\delta-\frac{0.035}{\log\log n}.
\]

It remains to consider the integers for which
$p_m<10^9$.

In that case $\log N_m\le 10^9\log(10^9)$.
For $N_m\ge 6$, the Rosser--Schoenfeld bound quoted in
\cite[Eq.~(1.1)]{Nicolas2012} gives
\[
\frac{n}{\varphi(n)}\le \frac{N_m}{\varphi(N_m)}
\le \e^\gamma\log\log N_m+\frac{2.51}{\log\log N_m}<100.
\]
The last inequality follows from $\log\log 6>1/2$,
$\log\log N_m<24$ and $\e^\gamma<2$.
For $m=1$ the ratio is at most $2$.
Thus for $\log n\ge \exp(100)$, $c(n)<0$,
whereas $\delta-0.035/\log\log n>0$.
We may therefore take $b=0.035$ and $T=\exp(100)$.
\end{proof}

\begin{theorem}[Effective restricted second-order upper bound]
\label{thm:effective}
Let $F$ be a fixed finite set of primes, and put
\[
a=\log P_F,\qquad b=0.035,\qquad T=\e^{100}.
\]
Define
\[
T_F=\max\left\{T,a,\e^2,16(\e^\gamma a/b)^4\right\},
\qquad A_F=\exp(T_F).
\]
Assume $\RH$. Then, for every $n\in S_F$ with $n>A_F$,
\[
c_F(n)<\delta_F,
\]
or, equivalently,
\begin{equation}
\label{eq:effective-criterion}
\frac{n}{\varphi(n)}<\e^{\gamma_F}\log\log n
+\frac{\delta_F}{\sqrt{\log n}}.
\end{equation}
Conversely, if $c_F(n)<\delta_F$ for all sufficiently large
$n\in S_F$, then $\RH$ holds. Thus $\RH$ is equivalent to the
eventual validity of \eqref{eq:effective-criterion}, and, under
$\RH$, $A_F$ is an explicit admissible threshold.
\end{theorem}

\begin{proof}
Assume $\RH$.

Write
\[
t=\log n,
\qquad
a=\log P_F.
\]

By Lemma~\ref{lem:quantitative}, for $t\geq T$,
\[
c(P_Fn)
\leq
\delta-\frac{b}{\log(t+a)}.
\]

For $t\geq T=\exp(100)$, we have
\[
\delta-\frac{b}{\log(t+a)}
\geq\delta-\frac{b}{100}>0.
\]
Since $0<\sqrt{t/(t+a)}\leq1$, the positive upper bound
may be multiplied by this factor without increasing it.

Applying Lemma~\ref{lem:transfer} and
Corollary~\ref{cor:correction}, we obtain
\begin{align*}
c_F(n)
&\leq
C_F
\left(
\delta-\frac{b}{\log(t+a)}
\right)
\sqrt{\frac{t}{t+a}}
+
\frac{\e^{\gamma_F}a}{\sqrt{t}}\\
&\leq
\delta_F
-\frac{C_Fb}{\log(t+a)}
+
\frac{\e^{\gamma_F}a}{\sqrt{t}}.
\end{align*}

Since $\e^{\gamma_F}=C_F\e^\gamma$, this becomes
\begin{equation}
\label{eq:effective-transfer-bound}
c_F(n)
\leq
\delta_F
-
C_F
\left(
\frac{b}{\log(t+a)}
-
\frac{\e^\gamma a}{\sqrt{t}}
\right).
\end{equation}

For $t>T_F$, we have $t+a\leq 2t$. The elementary inequality
$\log x\leq (4/\e)x^{1/4}$ for $x>0$ (obtained by maximizing
$\log x/x^{1/4}$) gives
\[
\log(t+a)\leq\log(2t)
\leq \frac{4\,2^{1/4}}{\e}t^{1/4}<2t^{1/4}.
\]
If $a>0$, the condition $t>16(\e^\gamma a/b)^4$ yields
$t^{1/4}>2\e^\gamma a/b$, and hence
\[
\frac{\e^\gamma a\log(t+a)}{\sqrt t}
<\frac{2\e^\gamma a}{t^{1/4}}<b.
\]
For $a=0$, the left-hand side is zero, so the same bound holds.

It follows from \eqref{eq:effective-transfer-bound}
that
\[
c_F(n)<\delta_F
\qquad(\log n>T_F).
\]

Since $A_F=\exp(T_F)$, this proves the asserted effective
upper bound under $\RH$.

Conversely, suppose that \eqref{eq:effective-criterion}
holds for all sufficiently large $n\in S_F$.

Then
\[
c_F(n)<\delta_F
\]
for all sufficiently large $n\in S_F$, so that
\[
\limsup_{\substack{n\to\infty\\n\in S_F}}
c_F(n)\leq\delta_F<+\infty.
\]

By Theorem~\ref{thm:main}, this implies $\RH$.
\end{proof}

\begin{remark}[Effectivity and comparison with Nicolas's bound]
The threshold $A_F$ is explicit but deliberately conservative.
In the unrestricted case $F=\varnothing$, it reduces to
\[
A_{\varnothing}=\exp(\e^{100}),
\]
which is substantially larger than the sharp threshold determined
by Nicolas \cite[Theorem~1.1, Eqs.~(1.7)--(1.11)]{Nicolas2024}.
The purpose of Theorem~\ref{thm:effective} is not to improve
Nicolas's unrestricted bound, but to transfer the sharp second-order
upper inequality to the restricted domain $S_F$, with an explicit
threshold depending on the excluded prime factors.
Determining substantially smaller thresholds, or the optimal
threshold for a given finite set $F$, remains a natural problem.
\end{remark}

\begin{corollary}[Two-sided restricted primorial criterion]
\label{cor:two-sided}
For every fixed finite set $F$ of primes, $\RH$ is equivalent to
\[
0<c_F(Q_j(F))<\delta_F
\]
for every sufficiently large $j$. Equivalently, for every
sufficiently large $j$,
\begin{align*}
\e^{\gamma_F}\log\log Q_j(F)
&<\frac{Q_j(F)}{\varphi(Q_j(F))}\\
&<\e^{\gamma_F}\log\log Q_j(F)
+\frac{\delta_F}{\sqrt{\log Q_j(F)}}.
\end{align*}
\end{corollary}
\begin{proof}
Under $\RH$, the lower bound follows from
Theorem~\ref{thm:generalized-nicolas} and the upper bound from
Theorem~\ref{thm:effective}, since $Q_j(F)\to\infty$.
Conversely, eventual positivity implies $\RH$ by
Theorem~\ref{thm:generalized-nicolas}.
\end{proof}

\subsection{Optimality of the second-order constant}

\begin{theorem}[Optimality]
\label{thm:optimality}
Let $F$ be a fixed finite set of primes.

Assume $\RH$. For every real number $B<\delta_F$,
there exist infinitely many $n\in S_F$ such that
\[
\frac{n}{\varphi(n)}
>
\e^{\gamma_F}\log\log n
+
\frac{B}{\sqrt{\log n}}.
\]

In fact, such integers may be chosen among
the restricted primorials $Q_j(F)$.

Consequently, under $\RH$, the set of real constants $B$
for which the strict upper bound $c_F(n)<B$ holds for all
sufficiently large $n\in S_F$ is exactly
$[\delta_F,+\infty)$. In particular, $\delta_F$ is both
its infimum and its minimum.
\end{theorem}

\begin{proof}
By Theorem~\ref{thm:main}, under $\RH$,
\[
\limsup_{j\to\infty}c_F(Q_j(F))
=\delta_F.
\]

If $B<\delta_F$, there are infinitely many
indices $j$ such that
\[
c_F(Q_j(F))>B.
\]

This is equivalent to the first asserted
inequality.

Theorem~\ref{thm:effective} establishes an
eventual upper bound with $B=\delta_F$,
whereas the preceding argument excludes
every smaller constant.
\end{proof}

\begin{corollary}
\label{cor:larger-constants}
For every fixed finite set $F$ and every real
number $B\geq\delta_F$, the Riemann hypothesis
is equivalent to the assertion that
\[
\frac{n}{\varphi(n)}
<
\e^{\gamma_F}\log\log n
+
\frac{B}{\sqrt{\log n}}
\]
for every sufficiently large $n\in S_F$.
\end{corollary}

\begin{proof}
The forward implication follows from
Theorem~\ref{thm:effective}.

The reverse implication follows from the
unboundedness of $c_F$ under the failure of
$\RH$, established in Theorem~\ref{thm:main}.
\end{proof}

\section{Applications}
\subsection{Exclusion of the first \texorpdfstring{$k$}{k} primes}

We now specialize the preceding results to
\[
F_k=\{p_1,\ldots,p_k\}.
\]

For every integer $k\geq0$, put (with $F_0=\varnothing$ and $P_0=1$)
\[
P_k=\prod_{i=1}^{k}p_i,
\qquad
S_k=\{n\in\N:\gcd(n,P_k)=1\},
\]
and
\begin{equation}
\label{eq:gamma-k}
\gamma_k
=
\gamma+
\sum_{i=1}^{k}
\log\left(1-\frac1{p_i}\right).
\end{equation}

The corresponding restricted primorials are
\[
N_j^{(k)}
=
\prod_{i=k+1}^{k+j}p_i
=
\frac{N_{k+j}}{P_k}.
\]

Since $Q_j(F_k)=N_j^{(k)}$ and $\gamma_{F_k}=\gamma_k$,
Theorem~\ref{thm:generalized-nicolas} gives, for each fixed $k\geq0$,
\[
\RH\quad\Longleftrightarrow\quad
\frac{N_j^{(k)}}{\varphi(N_j^{(k)})}
>\e^{\gamma_k}\log\log N_j^{(k)}
\quad\text{for every }j\geq1.
\]

For $n\in S_k$, $n\geq2$, define
\begin{equation}
\label{eq:ck}
c_k(n)=
\left(
\frac{n}{\varphi(n)}
-\e^{\gamma_k}\log\log n
\right)\sqrt{\log n},
\end{equation}
and
\begin{equation}
\label{eq:delta-k}
\delta_k
=
\e^{\gamma_k}(4+\gamma-\log(4\pi)).
\end{equation}

\begin{corollary}
\label{cor:fixed-k}
For every fixed integer $k\geq0$,
\[
\boxed{
\limsup_{\substack{n\to\infty\\n\in S_k}}
c_k(n)
=
\begin{cases}
\delta_k,&\text{if $\RH$ holds},\\
+\infty,&\text{if $\RH$ fails}.
\end{cases}
}
\]

Furthermore, there exists an effectively
computable constant $A_k$ such that $\RH$
is equivalent to
\[
\frac{n}{\varphi(n)}
<
\e^{\gamma_k}\log\log n
+
\frac{\delta_k}{\sqrt{\log n}}
\]
for every $n\in S_k$ with $n>A_k$.
\end{corollary}

\begin{proof}
Apply Theorems~\ref{thm:main}
and \ref{thm:effective} with $F=F_k$.
\end{proof}

For $k\geq1$, the constants satisfy the recurrence relations
\begin{equation}
\label{eq:gamma-recurrence}
\gamma_k-\gamma_{k-1}
=
\log(p_k-1)-\log p_k
\end{equation}
and
\begin{equation}
\label{eq:delta-recurrence}
\delta_k
=
\left(1-\frac1{p_k}\right)\delta_{k-1},
\qquad k\geq1.
\end{equation}

In particular,
\[
\delta_0=\delta.
\]

\paragraph{Numerical illustration.}
The following values were computed using cumulative sums of logarithms
and Euler factors for the first $200000$ admissible primes. The last
column records the largest tested index $j$ with
$c_F(Q_j(F))>\delta_F$;
it is not a certified global last exception.
\begin{center}
\begin{tabular}{lrr}
$F$ & $\delta_F$ (rounded) & \shortstack[r]{Largest tested index $j$ with\\$c_F(Q_j(F))>\delta_F$}\\ \hline
$\varnothing$ & 3.6444150964 & 120568\\
$\{2\}$ & 1.8222075482 & 120762\\
$\{2,3\}$ & 1.2148050321 & 121115\\
$\{2,3,5\}$ & 0.9718440257 & 172683\\
$\{3,7\}$ & 2.0825229122 & 172426\\
\end{tabular}
\end{center}
These finite numerical observations are not used in the proofs.
Appendix~\ref{app:repro} provides executable reproduction code
and records the arithmetic precision and software versions.

\subsection{The odd-integer case}

Taking $F=\{2\}$, we have
\[
S_1=\{n\in\N:n\text{ is odd}\},
\qquad
\e^{\gamma_1}=\frac{\e^\gamma}{2},
\qquad
\delta_1=\frac{\delta}{2}.
\]

Thus Theorem~\ref{thm:main} yields the following
criterion involving odd integers only.

\begin{corollary}[Odd second-order criterion]
\label{cor:odd}
The Riemann hypothesis is equivalent to
\[
\limsup_{\substack{n\to\infty\\n\text{ odd}}}
\left(
\frac{n}{\varphi(n)}
-\frac{\e^\gamma}{2}\log\log n
\right)\sqrt{\log n}
=
\frac{\e^\gamma}{2}
(4+\gamma-\log(4\pi)).
\]

If the Riemann hypothesis fails, the upper
limit is $+\infty$.
\end{corollary}

\begin{proof}
Apply Theorem~\ref{thm:main} with $F=\{2\}$.
\end{proof}

\begin{corollary}[Effective odd-integer inequality]
There exists an effectively computable constant
$A_1$ such that the Riemann hypothesis is
equivalent to
\[
\boxed{
\frac{n}{\varphi(n)}
<
\frac{\e^\gamma}{2}
\left(
\log\log n+
\frac{4+\gamma-\log(4\pi)}
{\sqrt{\log n}}
\right)
}
\]
for every odd integer $n>A_1$.
\end{corollary}

\begin{proof}
Apply Theorem~\ref{thm:effective} with $F=\{2\}$.
\end{proof}

\subsection{A normalized formulation}

It is useful to eliminate the dependence of the
critical constant on the excluded set of primes.

For $n\in S_F$, $n\geq2$, put
\begin{equation}
\label{eq:normalized-discrepancy}
\mathcal{D}_F(n)
=
\e^{-\gamma_F}c_F(n).
\end{equation}

Equivalently,
\[
\mathcal{D}_F(n)
=
\left(
\e^{-\gamma_F}\frac{n}{\varphi(n)}
-\log\log n
\right)\sqrt{\log n}.
\]

Define
\[
\mathcal{D}(n)=\e^{-\gamma}c(n)
\]
and
\[
\kappa=4+\gamma-\log(4\pi).
\]

The transfer identity takes the form
\begin{equation}
\label{eq:normalized-transfer}
\boxed{
\mathcal{D}_F(n)
=
\mathcal{D}(P_Fn)
\sqrt{\frac{\log n}{\log(P_Fn)}}
+
\sqrt{\log n}
\log\left(
1+\frac{\log P_F}{\log n}
\right).
}
\end{equation}

\begin{corollary}[Universal normalized constant]
For every fixed finite set $F$ of primes,
\[
\boxed{
\limsup_{\substack{n\to\infty\\n\in S_F}}
\mathcal{D}_F(n)
=
\begin{cases}
\kappa,&\text{if $\RH$ holds},\\
+\infty,&\text{if $\RH$ fails}.
\end{cases}
}
\]

Moreover, under $\RH$,
\[
\mathcal{D}_F(n)<\kappa
\]
for every sufficiently large $n\in S_F$.
\end{corollary}

\begin{proof}
Divide the identities and inequalities in
Theorems~\ref{thm:main} and \ref{thm:effective}
by $\e^{\gamma_F}>0$.
\end{proof}

This formulation shows that the second-order
critical constant is independent of the finite
set of excluded primes after the natural
Euler-product normalization.

\section{Concluding remarks}

The restricted first-order extremal values of
the divisor-sum and reciprocal totient functions
follow from the general theory of T\'oth and
Wirsing.

Theorem~\ref{thm:generalized-nicolas} establishes a first-order
primorial criterion for arbitrary fixed finite excluded sets.
Together with the effective second-order upper inequality, it gives
the two-sided primorial criterion in Corollary~\ref{cor:two-sided}.

The present results also concern the finer
second-order behavior of the reciprocal totient
function. The exact transfer identity
\eqref{eq:transfer} shows that excluding a fixed
finite set of primes introduces, after accounting for the
finite Euler-product factor, a multiplicative adjustment of
the form $1+O_F((\log n)^{-1})$ and an additive correction
of order $O_F((\log n)^{-1/2})$. The same structure persists
in the normalized formulation.

Along restricted primorials, this correction
preserves the second-order upper and lower
limits of Nicolas's classical discrepancy,
up to multiplication by the corresponding
finite Euler product.

Under the Riemann hypothesis, the resulting
critical constant is
\[
\delta_F
=
\e^{\gamma_F}(4+\gamma-\log(4\pi)).
\]

If the Riemann hypothesis fails, the restricted
discrepancy is unbounded above and below along
restricted primorials.

Furthermore, the quantitative upper bound derived in
Lemma~\ref{lem:quantitative} from Nicolas's estimates
dominates the finite-factor correction and yields an
effective restricted inequality at the exact critical
constant.

Under $\RH$, the least admissible positive integer threshold is
\[
A_F^{\min}=\max\bigl(\{1\}\cup\{n\in S_F:n\geq2,\ c_F(n)\geq\delta_F\}\bigr).
\]
The set is finite by Theorem~\ref{thm:effective}. Determining
this threshold and its dependence on $F$ remains a natural question. Another direction is to
investigate analogous second-order transfer
principles for other multiplicative arithmetic
functions, including the divisor-sum function.

All the results established here concern fixed
finite sets of excluded primes. Extensions to
varying or infinite sets require additional
uniform estimates and are not addressed in
the present paper.


\appendix
\section{Numerical reproducibility}
\label{app:repro}
For each excluded set $F$, put $L_j=\sum_{i\leq j}\log q_i$ and
$H_j=-\sum_{i\leq j}\log(1-1/q_i)$. The computed difference is
\[
(\exp(H_j)-\e^\gamma C_F\log L_j)\sqrt{L_j}-C_F\delta.
\]
The following Python code reproduces the numerical illustration.
It was executed with Python 3.13.5, NumPy 2.3.5 and SymPy 1.14.0,
using \texttt{numpy.longdouble} with 63 stored fraction bits
(64-bit significand precision). All five displayed rows were reproduced.
The code uses floating-point arithmetic, not certified interval arithmetic;
its output is illustrative and is not used in any proof.

{\small
\begin{verbatim}
import sys
import numpy as np
import sympy as sp
from sympy import primerange

D = np.longdouble
N = 200_000
gamma = D('0.577215664901532860606512090082402431')
pi = D('3.141592653589793238462643383279502884')
delta = np.exp(gamma)*(4+gamma-np.log(4*pi))
primes = np.array(list(primerange(2, 2_800_000)))
print(sys.version.split()[0], np.__version__, sp.__version__, np.finfo(D).nmant)
assert np.finfo(D).nmant >= 63
for F in [(), (2,), (2,3), (2,3,5), (3,7)]:
    q = primes[~np.isin(primes, F)][:N].astype(D)
    assert len(q) == N
    C = np.prod(1-1/np.array(F, dtype=D), dtype=D)
    L = np.cumsum(np.log(q), dtype=D)
    H = -np.cumsum(np.log1p(-1/q), dtype=D)
    E = (np.exp(H)-np.exp(gamma)*C*np.log(L))*np.sqrt(L)-C*delta
    J = np.flatnonzero(E > 0)[-1]+1
    value = np.format_float_positional(
        C*delta, precision=10, fractional=True, unique=False)
    print(F, value, J, E[J-1], E[J])
\end{verbatim}
}

\end{document}